\documentclass{asl}
\DeclareTextSymbolDefault{\textsection}{OMS}
\DeclareTextSymbolDefault{\textbullet}{OMS}
\usepackage{enumitem}
\usepackage{hyperref}
\hypersetup{hidelinks,pdftitle={Beautiful Pairs and Elimination of $\exists^\infty$ in Continuous Logic}}
\title[Beautiful Pairs and Elimination of $\exists^\infty$ in Continuous Logic]{Beautiful Pairs and Elimination of $\exists^\infty$ in Continuous Logic}
\author{Jiang, Chuyin}
\revauthor{Jiang, Chuyin}

\address{Department of Mathematics\\
Peking University\\
Beijing, China}
\email{chuyin\_jiang@outlook.com}

\newcommand{\D}{\mathcal D}
\newcommand{\U}{\mathcal U}

\newcommand{\eps}{\varepsilon}

\newcommand{\fixnf}{\mathrm{NFCP}_{\mathrm{fix}}}

\newcommand{\bp}{\mathrm{bp}}

\newcommand{\St}{\mathrm{T}}
\newcommand{\kk}{\kappa}
\newcommand{\Th}{\operatorname{Th}}
\newcommand{\tp}{\operatorname{tp}}

\newcommand{\bdot}{\mathbin{\dot-}}

\newcommand{\Cl}{\mathcal K}

\newcommand{\defc}{\mathcal K_{\mathrm{def}}}

\newcommand{\impp}{\Longrightarrow}

\theoremstyle{plain}
\newtheorem{theorem}{Theorem}[section]
\newtheorem{lem}[theorem]{Lemma}
\newtheorem{prop}[theorem]{Proposition}
\newtheorem{cor}[theorem]{Corollary}
\theoremstyle{definition}
\newtheorem{defn}[theorem]{Definition}

\newtheorem{rem}[theorem]{Remark}
\newtheorem*{thma}{Theorem A}

\renewcommand{\qedsymbol}{\ensuremath{\square}}

\def\CM{\mathcal{M}}

\begin{document}
\begin{abstract}
For stable theories in classical logic, the property
of beauty transfer is equivalent to the non-finite
cover property and to elimination of $\exists^\infty$
in $T^{\mathrm{eq}}$.
In this paper, we develop a general framework for
beautiful pairs in continuous logic and extend the
notion of elimination of $\exists^\infty$ to the
continuous setting in terms of definability.
With these notions, we recover the equivalence for
stable continuous theories, working in metric
imaginary sorts for elimination of $\exists^\infty$.
In a countable language, these conditions are also
equivalent to minimality in the continuous Keisler order.
\end{abstract}
\maketitle

\section{Introduction}

The study of pairs of models traces back to Robinson's
work on pairs of algebraically closed fields
\cite{Robinson1959}.
For a complete stable theory $T$, Poizat
\cite{c32c7725-55d8-3256-b83a-0329d3ed742a}
introduced the notion of \emph{belles paires} and
showed that all such pairs are elementarily
equivalent. Moreover, saturated models
of their common theory are exactly the belles paires if
and only if $T$ has the non-finite cover property
(NFCP). We refer to this property as beauty transfer. 
For stable theories, NFCP is also equivalent to
elimination of $\exists^\infty$ in $T^{\mathrm{eq}}$
\cite{Shelah1990}. This notion was later generalized to broader context. Ben Yaacov, Pillay, and Vassiliev
\cite{BENYAACOV2003235} introduced \emph{lovely pairs} in simple theories. Pairs of o-minimal structures were studied by
Baisalov and Poizat \cite{Baisalov1998PairsOO}. More recently, Cubides Kovacsics, Hils, and Ye
\cite{CHY} introduced \emph{beautiful pairs} for NIP theories,
which includes both the stable and the o-minimal cases. The theory of beautiful pairs is closely related to
the study of spaces of definable types.
Hrushovski and Loeser \cite{HL} gave a model-theoretic
analogue of Berkovich analytification using spaces
of stably dominated types.
Cubides Kovacsics and Ye \cite{CY} obtained
pro-definability of spaces of definable types using stably embedded pairs, and \cite{CHY} established the
strict pro-definability of spaces of stably dominated types in ACVF.

Continuous logic extends first-order logic to metric structures such as probability algebras and Hilbert spaces. In this framework, formulas need not be simply true
or false, but can take values in $[0,1]$, intuitively measuring how far they are from being true. Continuous model theory mirrors many constructions and properties of discrete model theory, but subtle issues arise from the richer topology induced by the underlying metric. The notion of \emph{lovely pairs} was extended to
compact abstract theories by Ben Yaacov
\cite{7eef31c6-ec52-3a85-85fd-81b6adc6a86a}.

In this paper, we develop a general theory of beautiful
pairs in the framework of continuous logic and investigate
the model-theoretic properties that govern beauty transfer
in the metric setting.
By giving an appropriate notion of elimination of
$\exists^\infty$ in continuous logic, we establish the
following equivalences, recovering the classical
characterization of beauty transfer.
\begin{thma}
Let \(T\) be a complete stable continuous theory in
a language \(L\).
The following are equivalent.
\begin{enumerate}[label=\textup{(\roman*)}]

\item For every finite set \(\Delta\) of formulas
with a fixed tuple of free variables \(x\) and every
\(\varepsilon>0\), there exists \(m(\Delta,\varepsilon)\geq 1\) such that,
in any model of \(T\), every finite family of instances
of \(\Delta\) is \(\varepsilon\)-satisfiable whenever
each subfamily of size at most \(m\) has joint
infimum zero (\(\fixnf\)).

\item For every finite tuple of variables, every finite
projection of the image of the formula-wise uniform
canonical base map is definable.

\item For every \(\kk>|L|+\aleph_0\), a model of the
full theory \(T_{\bp}\) is \(\kk\)-saturated if and
only if it is \(\kk\)-beautiful (\textbf{beauty transfer}).

\item For some \(\kk>|L|+\aleph_0\), there is a model
of \(T_{\bp}\) which is both \(\kk\)-saturated and
\(\kk\)-beautiful.

\item \(E_\infty\) is definable for every formula in
metric imaginary sorts
\textup{(Theorem~\ref{packthm})}.

\end{enumerate}
Moreover, when the language is countable, the above
conditions are equivalent to minimality in the
continuous Keisler order.
\end{thma}
\section{Conventions}\label{start}

We work in continuous logic with truth value zero.
All theories are assumed to be complete unless
otherwise stated. All metrics and formula values
are in $[0,1]$.

Throughout the paper, we work with the full system
of continuous connectives generated by
\[
\neg u=1-u,\qquad \frac{u}{2},\qquad
u\bdot v=\max(u-v,0),
\]
together with dyadic truth constants
\cite[Cor.~1.6]{BYU}.
We use $\wedge$ and $\vee$ for minimum and maximum,
respectively, and write $u_+=\max(u,0)$.

Let $T$ be an $L$-theory and let
$\tau=|L|+\aleph_0$. With the specified
connectives, the collection of $L$-formulas has
cardinality at most $\tau$.
By Morleyization, we may assume whenever necessary
that $T$ eliminates quantifiers, without increasing
the cardinality of the language beyond $\tau$.

For a finite tuple of variables $x$, we write $M^x$
for the product of the corresponding sorts in $M$,
equipped with the maximum metric.
We denote $\St_x(A)$ the space of complete
$x$-types over $A$, and $\varphi^p(b)$ the value
of $\varphi(x,b)$ in the type $p$.

By a definable predicate we mean a uniform limit
of formulas in the above system. In particular,
any continuous combination of finitely many formulas
is a definable predicate. 
Unless otherwise stated, definability means
parameter-free definability uniformly in models of $T$.

All saturation cardinals $\kk$ considered below
satisfy $\kk>\tau$. By continuity, saturation over
sets of cardinality less than $\kk$ suffices for
sets of density character less than $\kk$.

\begin{defn}\label{nf}
Fix a finite tuple \(x\) and a finite nonempty set of formulas
\(\Delta=\{\varphi_i(x,y_i):0\le i<k\}\). For \(M\models T\), let \(F\)
be a finite family of instances \(\varphi_i(x,b)\), with \(i<k\) and
\(b\in M^{y_i}\). We write
\[v_M(F)=\inf_{a\in M^x}\max_{\sigma\in F}\sigma^M(a)\] with
\(v_M(\varnothing)=0\).
We say that \(T\) has \(\fixnf\) if, for every such \(\Delta\) and every
\(\eps>0\), there is an integer \(m=m(\Delta,\eps)\ge1\) such that for
every \(M\models T\) and every finite family \(F\) as above,
\begin{equation}\tag{1}\label{eqnf}
 \bigl[v_M(J)=0\ \text{for every }J\subseteq F,\ |J|\le m\bigr]
       \impp v_M(F)<\eps .
\end{equation}
\end{defn}
For classical theories regarded as continuous theories
with the discrete metric, this definition coincides
with the usual non-finite cover property.\\
By passing to a sufficiently
saturated elementary extension, it suffices to consider sufficiently saturated models
and exact local realizations. Moreover, we have the following: 

\begin{prop}\label{variants}
If \(T\) has \(\fixnf\), then for
each \(\Delta\) and \(\eps>0\) some \(m\ge1\) satisfies
\[
 v_M(F)\le \max_{J\subseteq F,\ |J|\le m}v_M(J)+\eps
\]
for all \(M\models T\) and all finite families \(F\) of instances of
\(\Delta\). In particular, one may replace the zero premise of
Definition~\ref{nf} by \(v_M(J)\le\eta\) for some \(\eta>0\) chosen
along with \(m\).
\end{prop}
\begin{proof}
Choose a finite partition of $[0,1]$ with dyadic
endpoints and intervals of length at most $\varepsilon/2$.
Let $R$ be the set of endpoints. Applying
\(\fixnf\) with tolerance $\varepsilon/2$ to the
truncated formulas $\varphi_i(x,y_i)\bdot r$,
for $i<k$ and $r\in R$, gives the desired bound by
taking $r\in R$ to be the least above or equal to
the maximal local infimum.
\end{proof}

\begin{rem}[The restriction on free variables]\label{scope}
The restriction to a fixed tuple of free variables
is essential. If the number of free variables may vary, as permitted by one interpretation
of Definitions 7.3, 7.5 and 7.6 in \cite{K},
the resulting property fails in every theory with
a nontrivial metric sort.

Specifically, fix two elements $a,b$ of the same sort
with $d(a,b)=s>0$. For each $n\geq2$, consider
the conditions
\[
d(x_1,a)=0,\quad d(x_n,b)=0,
\]
\[
\min(d(x_j,a),d(x_j,b))=0
\quad (1\leq j\leq n),
\]
\[
d(x_i,x_{i+1})=0
\quad (1\leq i<n).
\]
For every $m<n-1$, any subsystem of at most $m$
conditions is satisfiable, since it omits some
condition $d(x_i,x_{i+1})=0$, and we may take
$x_j=a$ for $j\leq i$ and $x_j=b$ for $j>i$.

On the other hand, the joint infimum of the entire
system is at least $s/4$, since the closed balls
of radius $s/4$ around $a$ and $b$ are separated
by a distance of at least $s/2$.
\end{rem}

\begin{prop}
    If $T$ has $\fixnf$, then $T$ is stable. 
\end{prop}\label{nfcp implies stable}
\begin{proof}
The following argument is due to J.~E.~Hanson and appears in my dissertation
\cite[Prop.~7]{J}.
Suppose $T$ is unstable and let $\CM\models T$. 
Choose dyadic $0\le r<s\le 1$ and sequences $(a_i)_{i\in\omega},(b_j)_{j\in\omega}$ witnessing instability, i.e.
\[
\begin{aligned}
\varphi(a_i,b_j) &\le r && \text{ if } i\le j,\\
\varphi(a_i,b_j) &\ge s && \text{ if } i> j.
\end{aligned}
\]

Let $u:[0,1]\to[0,1]$ be the continuous function
\(
u(t)=\min\Bigl(1,\max\bigl(0,\tfrac{t-r}{\,s-r\,}\bigr)\Bigr).
\)

Set $\varphi'(x,y)=u(\varphi(x,y))$. Then $\varphi'$ is again a (continuous) formula, and moreover
\[
\begin{aligned}
\varphi'(a_i,b_j) &=0 \quad && \text{if } i\le j,\\
\varphi'(a_i,b_j) &=1 \quad && \text{if } i> j.
\end{aligned}
\]
Replacing $\varphi$ by $\varphi'$ we may assume $r=0$ and $s=1$, and fix $\varepsilon=\frac{1}{4}$.
For arbitrary $n$, define
\begin{equation*}
    \begin{aligned}
        \psi(x_1,x_2,y)
=
\max\Big\{&
|\varphi(x_1,y)-\varphi(x_2,y)|,\, \\
&\min\{\varphi(x_1,y),1-\varphi(x_1,y)\},\,
\min\{\varphi(x_2,y),1-\varphi(x_2,y)\}
\Big\},
    \end{aligned}
\end{equation*}

and
\(
\chi(x_1,x_2,y)
=
\big|\varphi(x_1,y)+\varphi(x_2,y)-1\big|.
\)

Set
\(
\Delta
=
\{\psi(a_i,a_{i+1},y):1\le i<n\}
\cup
\{\chi(a_1,a_n,y)\}.
\)

\medskip
\noindent\textbf{Claim 1.}
Every proper subset of $\Delta$ is satisfiable.\\
Explicitly, $b_j \models \Delta \setminus \{\psi(a_j,a_{j+1},y)\}$ for $1\leq j < n$, and $b_{n}\models \Delta \setminus \{\chi(a_1,a_n,y)\}$. \\
    \textbf{Claim 2:} $\Delta$ is not $\frac{1}{4}$-satisfiable.\\
    Suppose for contradiction there is $b\in\CM$ such that $$\psi(a_i,a_{i+1},b)\leq\frac{1}{4} \text{ for each } 1\leq i <n$$ and $\chi(a_1,a_n,b)\leq 1/4$ 
    Then for each $1\le i\le n$, 
$\varphi(a_i,b)\le \tfrac14$ or $\varphi(a_i,b)\ge \tfrac34$.\\
 Without loss of generality, we may assume $\varphi(a_1,b)\leq \frac{1}{4}$.\\ Inductively, if $\varphi(a_i,b)\leq 1/4 \text{ and } |\varphi(a_i,b)-\varphi(a_{i+1},b)|\leq 1/4$, then one must have $$\varphi(a_{i+1},b)\leq\frac{1}{2}<\frac{3}{4}$$ hence $\varphi(a_{i+1},b)\leq \frac{1}{4}$ Therefore, $\varphi(a_i,b)\leq \frac{1}{4}$ for all $1\leq i\leq n$. However, this leads to $$|\varphi(a_1,b)+\varphi(a_n,b)-1|\geq \frac{1}{2}>\frac{1}{4}$$ A contradiction. 
Thus \(\fixnf\) implies stability.
\end{proof}

\medskip
\begin{rem}
The property \(\fixnf\) also holds for any finite family of definable predicates.
For tolerance \(\eps\), approximate each predicate by a formula within
\(\eps/8\), truncate the approximation by subtracting \(\eps/8\) down
to zero, and apply \(\fixnf\) at \(\eps/2\). The local zero-infimum premise follows from
the old one and the resulting error is at most \(3\eps/4\).
Thus definitional expansions on the same sorts do not change the result.
\end{rem}

\begin{rem}
\label{Metric imaginary sorts}
We use metric imaginaries as in \cite[Def.~2.16]{H},
allowing countable products, metric completions of
quotients by definable pseudometrics, and definable
subsets.

$\fixnf$ is preserved under these constructions.
For product and quotient sorts, this follows by
uniform approximation using finitely many coordinates
and representatives, respectively. For definable subsets
$D$, it suffices to include the condition $d(x,D)=0$
and use uniform continuity.
\end{rem}

\section{Beautiful pairs}\label{pairs}
Let \(T\) be stable and let \(L_P\) be the language of pairs,
with \(P\) interpreted as distance to the distinguished submodel.
As in Section~\ref{start}, we may name a dense subset of formulas
so that embeddings preserve \(L\)-formula values.
Write \(\langle B\rangle\) for the closed \(L\)-substructure
generated by \(B\).

\begin{defn}\label{defpair}
\begin{enumerate}
\item An \(L_P\)-structure \(\mathcal A=(A,P(A))\) is called a
\emph{stably embedded pair} (or s.e.-pair) if:
\begin{enumerate}
\item \(P(A)\models T\);
\item \(A\) embeds into a model \(M\models T\) in which
\(P(A)\preceq M\);
\item \(\tp(A/P(A))\) is definable.
\end{enumerate}
We denote by \(\defc\) the class of all s.e.-pairs.

\item Let \(\mathcal A,\mathcal B\in\defc\). A \emph{bp-embedding}
\(f:\mathcal A\to\mathcal B\) is an \(L_P\)-embedding such that
\(f(P(A))\preceq P(B)\) and
\[
\tp(f(A)/P(B))=
\tp(f(A)/f(P(A)))|_{P(B)},
\]
where the right-hand side denotes the unique definable extension.

\item We write \(\mathcal A\subseteq_{\bp}\mathcal B\) if the
inclusion is a bp-embedding, and refer to the class of all s.e.-pairs as the full class, denoted \(\defc\).
\end{enumerate}
\end{defn}

Condition (1c) holds by stability \cite[\S1]{CB}; when writing
\(\tp(A/P(A))\), we understand its type through its finite subtuples.

\begin{rem}[Base extensions]
Let \(\mathcal A=(A,P(A))\in\defc\) and let
\(B\succeq P(A)\). Fix a dense enumeration \(a\) of \(A\)
and let \(a'\) realize the definable extension of
\(\tp(a/P(A))\) over \(B\). Then
\[
\mathcal A_B=(\langle a'B\rangle,B)
\]
is an s.e.-pair, and the maps induced by \(a\mapsto a'\) and
the inclusion of \(B\) are bp-embeddings of \(\mathcal A\) and
\((B,B)\), respectively. Distances to the distinguished
submodel are preserved by taking infima of definitions.
By uniqueness of definable extensions,
\(\mathcal A_B\) is unique up to bp-isomorphism over
\(\mathcal A\) and \(B\).
We call \(\mathcal A_B\) the \emph{base extension} of
\(\mathcal A\) to \(B\).
\end{rem}

\begin{defn}\label{natural}
A subclass \(\Cl\subseteq\defc\) is called a \emph{natural class}
if the following hold.
\begin{enumerate}
\item \(\Cl\) is closed under bp-isomorphisms.
\item For every \(N\models T\), the trivial pair \((N,N)\)
belongs to \(\Cl\).
\item \(\Cl\) is closed under closed bp-substructures.
\item If \(\mathcal A\in\Cl\) and \(B\succeq P(A)\), then
\(\mathcal A_B\in\Cl\) (closed under base extensions).
\item If \(\mathcal A=(A,P(A))\in\defc\) and
\((\langle P(A)a\rangle,P(A))\in\Cl\) for every finite tuple
\(a\) from \(A\), then \(\mathcal A\in\Cl\).
\end{enumerate}
We also assume that \(\Cl\)
is closed under completed increasing unions of bp-chains, and write \(\Cl_{\lambda}\) for the members of \(\Cl\) of density
character less than \(\lambda\).
\end{defn}

\begin{defn}\label{rich}
Let \(\Cl\) be a natural class and let \(\kk>\tau\).
A pair \(\mathcal M\in\Cl\) is \(\kk\)-\(\Cl\)-beautiful if,
for any bp-embeddings \(f:\mathcal A\to\mathcal M\) and
\(g:\mathcal A\to\mathcal B\), with
\(\mathcal A,\mathcal B\in\Cl_{\kk}\), there exists a bp-embedding
\(h:\mathcal B\to\mathcal M\) such that \(h\circ g=f\).

When \(\tau^+\)-\(\Cl\)-beautiful pairs exist, we denote their
common \(L_P\)-theory by \(T_{\bp}(\Cl)\). We say that
\(T_{\bp}(\Cl)\) has \emph{beauty transfer} if, for every
\(\kk>\tau\), a model of \(T_{\bp}(\Cl)\) is \(\kk\)-saturated
if and only if it is \(\kk\)-\(\Cl\)-beautiful.
When \(\Cl=\defc\), we omit \(\Cl\).
\end{defn}

\begin{lem}[Small bp-subpairs]\label{hull}
Let \(\mathcal M=(M,P(M))\in\defc\) and let \(\kk>\tau\).
Every subset of \(M\) of density character less than \(\kk\)
is contained in a bp-subpair of \(\mathcal M\) of density character
less than \(\kk\). If a bp-subpair of density character less than
\(\kk\) is prescribed, the new bp-subpair may be chosen to contain
it as a bp-substructure.
\end{lem}

\begin{proof}
By definability of types and downward
L\"owenheim--Skolem, choose \(N\preceq P(M)\)
of the required density character containing the
parameters defining the types over \(P(M)\) of
all finite subtuples of a dense enumeration \(a\)
of the given set and any prescribed bp-subpair.
Then
\[
(\langle Na\rangle,N)\subseteq_{\bp}\mathcal M.
\]
The remaining assertions follow immediately.
\end{proof}

\begin{prop}[Existence and elementary pairs]\label{exist}
Let \(\Cl\) be a natural class satisfying the chain closure
assumption in Definition~\ref{natural}. The following are equivalent.
\begin{enumerate}
\item \(\Cl\) has the amalgamation property for bp-embeddings.
\item For every \(\kk>\tau\), there exists a
\(\kk\)-\(\Cl\)-beautiful pair.
\end{enumerate}
When these conditions hold, the beautiful pairs have a common
complete \(L_P\)-theory. They are elementary pairs of models of
\(T\) if and only if \(\Cl\) has the following extension property:
for every \(\mathcal A=(A,P(A))\in\Cl\), finite tuple
\(a\) from \(A\), formula \(\varphi(x,y)\) with \(a\)
of the sorts of \(y\), and \(\eta>0\), there is a bp-extension
\(\mathcal B=(B,P(B))\in\Cl\) and a tuple \(b\) from \(B\)
such that
\[
\varphi(b,a)<\inf_x\varphi(x,a)+\eta,
\]
where the infimum on the right is computed in a model of \(T\)
containing \(A\).
\end{prop}
\begin{proof}
The equivalence of (1) and (2) follows from the usual
Fra\"iss\'e-type argument, taking completed unions at
limit stages. For the forward direction, construct
a chain of regular length greater than \(\kk\), so that
every extension diagram of density character less than
\(\kk\) occurs at some stage. Conversely, every member
of \(\Cl_{\kk}\) embeds into a \(\kk\)-\(\Cl\)-beautiful
pair first embedding a small trivial subpair and
then applying beauty.

By Lemma~\ref{hull}, the small bp-isomorphisms between
beautiful pairs have the back-and-forth property.
In particular, the beautiful pairs are elementarily
equivalent.

If the beautiful pairs are elementary pairs, every
member of \(\Cl\) embeds into a sufficiently beautiful
pair, which gives the extension property.

Conversely, the extension property and
beauty give approximate witnesses for every formula
with parameters from the pair. The conclusion follows
from the continuous Tarski--Vaught criterion.
\end{proof}

\subsection{Beauty transfer}
The following proposition gives the equivalence between (iii) and (iv) in \textbf{Theorem A}.
\begin{prop}\label{one}
Suppose that, for some \(\kk_0>\tau\), there exists an
elementary pair \(\mathcal M_0\) which is both
\(\kk_0\)-saturated and \(\kk_0\)-\(\Cl\)-beautiful.
Then \(T_{\bp}(\Cl)\) has beauty transfer.
\end{prop}
\begin{proof}
Write \(T_{\bp}(\Cl)=\Th(\mathcal M_0)\).
Every model of this theory is an elementary pair.
Fix \(\kk>\tau\) and a \(\kk\)-saturated model
\(\mathcal M=(M,P(M))\models T_{\bp}(\Cl)\).

First we verify that \(\mathcal M\in\Cl\).
Let \(\mathcal A=(A,P(A))\subseteq_{\bp}\mathcal M\)
have density character at most \(\tau\).
By \(\kk_0\)-saturation, a dense enumeration of \(\mathcal A\)
has the same \(L_P\)-type as a tuple in \(\mathcal M_0\).
Its image is a bp-subpair: for any finite tuple \(a\) from
\(A\) and formula \(\varphi(x,y)\), writing
\(p=\tp(a/P(A))\), the condition
\[
\sup_{y\in P(M)}
  |\varphi(a,y)-d_p\varphi(y)|=0
\]
is expressed by \(L_P\)-conditions with parameters from
\(\mathcal A\), using formula approximations to the defining
predicate \(d_p\varphi\).
Hence \(\mathcal A\in\Cl\) by closure under bp-substructures.
By Lemma~\ref{hull}, every finite tuple \(a\) from \(M\)
belongs to such a bp-subpair. Its base extension to \(P(M)\)
contains \((\langle P(M)a\rangle,P(M))\) as a bp-substructure.
By Definition~\ref{natural}, \(\mathcal M\in\Cl\).

Let \(f:\mathcal A\to\mathcal M\) and
\(g:\mathcal A\to\mathcal B\) be bp-embeddings with
\(\mathcal A,\mathcal B\in\Cl_{\kk}\).
Identify \(\mathcal A\) with its images.
By saturation of \(P(M)\), embed \(P(B)\) into \(P(M)\)
over \(P(A)\), and identify \(P(B)\) with its image
\(N\preceq P(M)\). By base extension we may assume that
\(P(A)=P(B)=N\); the types of the two copies of \(A\) over
\(N\) agree by uniqueness of definable extensions.

Let \(b\) enumerate a dense subset of \(B\), including a
dense enumeration of \(A\). It suffices to realize the definable
extension of \(\tp(b/N)\) over \(P(M)\), with the coordinates
of \(A\) fixed. Consider the partial \(L_P\)-type given by
\[
\sup_{y\in P(M)}|\varphi(x,y)-d_p\varphi(y)|=0,
\]
for each finite subtuple of \(b\) and each formula
\(\varphi(x,y)\), where \(x\) denotes the corresponding
variables and \(p\) its type over \(N\). We include formulas
with no parameter variables. By formula approximations this
gives fewer than \(\kk\) variables and parameters.

Fix a finite subsystem of the partial type.
Choose $N_0\preceq N$ of density character at most
$\tau$ containing the parameters used in its definitions
and over which the joint type of the finitely many
entries involved is definable.
Let $\mathcal A_0\subseteq_{\bp}\mathcal B_0$ be the
pairs generated over $N_0$ by the entries from $A$
and by all the entries, respectively.

By $\kk_0$-saturation, a dense enumeration of
$\mathcal A_0$ has a realization in $\mathcal M_0$
with the same $L_P$-type.
By the preceding argument, the induced embedding
is a bp-embedding, which extends to $\mathcal B_0$
by $\kk_0$-beauty.
Hence the finite subsystem has infimum zero in
$\mathcal M_0$ and therefore in $\mathcal M$.

By \(\kk\)-saturation, the partial type is realized
in \(\mathcal M\).
Thus \(\mathcal M\) is \(\kk\)-\(\Cl\)-beautiful. 

Conversely, suppose that \(\mathcal M\) is
\(\kk\)-\(\Cl\)-beautiful, and let \(\mathcal M'\) be a
\(\kk\)-saturated elementary extension of \(\mathcal M\) in
the pair language. By the preceding argument, \(\mathcal M'\)
is also \(\kk\)-\(\Cl\)-beautiful. Every small bp-subpair
of \(\mathcal M\) is a bp-subpair of \(\mathcal M'\), by the
universal conditions used above. Given a type over a small subset
of \(M\), choose a small bp-subpair of \(\mathcal M\) containing
the parameters and a small bp-subpair of \(\mathcal M'\)
extending it and containing a realization of the type.
By beauty the latter embeds into \(\mathcal M\) over the former.
The back-and-forth argument in Proposition~\ref{exist} ensures
that the embedding preserves \(L_P\)-types. Thus \(\mathcal M\)
is \(\kk\)-saturated.
\end{proof}

\subsection{Relative saturation}
Note that \(\defc\) is a natural class and is closed
under completed increasing unions of bp-chains.
\begin{prop}\label{full}
Let \(\kk>\tau\). A pair \(\mathcal M=(M,P(M))\)
is \(\kk\)-beautiful for the full class \(\defc\) if and only if
\(P(M)\preceq M\models T\), \(P(M)\) is \(\kk\)-saturated,
and for every \(A\subseteq M\) of cardinality less than \(\kk\),
every type in finitely many variables over \(P(M)\cup A\)
is realized in \(M\). We call the last condition relative
\(\kk\)-saturation over \(P(M)\).
Such pairs exist for every \(\kk>\tau\).
\end{prop}
\begin{proof}
Beauty implies saturation of \(P(M)\) by considering trivial
pairs. By Proposition~\ref{exist}, \(\mathcal M\) is an
elementary pair, since \(\defc\) admits arbitrary extensions
with the same distinguished submodel.

Let \(a\) enumerate \(A\), and let \(b\) be a finite tuple
in an elementary extension of \(M\).
By Lemma~\ref{hull}, applied in that extension with \(P(M)\) fixed, choose \(N\preceq P(M)\) of density character less
than \(\kk\) containing parameters defining the types of all
finite subtuples of \(ab\) over \(P(M)\).
Then
\[
(\langle Na\rangle,N)
\subseteq_{\bp}
(\langle Nab\rangle,N),
\qquad
(\langle Na\rangle,N)\subseteq_{\bp}\mathcal M.
\]
By beauty there exists a bp-embedding of
\((\langle Nab\rangle,N)\) into \(\mathcal M\) over
\((\langle Na\rangle,N)\). The image of \(b\) realizes
\(\tp(b/P(M)a)\), as required.

Conversely, given a diagram as in Definition~\ref{rich}
with \(\Cl=\defc\), first embed \(P(B)\) into \(P(M)\)
over \(P(A)\). After identifying \(P(B)\) with its image,
extend the type of a dense enumeration of \(B\) by definitions
to \(P(M)\). It agrees on the coordinates of \(A\) with the
prescribed type over \(P(M)\). By relative \(\kk\)-saturation,
successively realize the extension in finitely many variables
with the coordinates of \(A\) fixed, and extend the map by continuity.

For existence, take a \(\kk\)-saturated model \(P(M)\) of
\(T\) and an elementary extension \(M\) which is saturated
at a cardinal greater than \(|P(M)|+\kk\).
\end{proof}

\section{Finite consistency and relative saturation}\label{forward}
We prove the equivalence of the first four conditions in Theorem A.
The common theory is the one in
Definition~\ref{rich} for the full class. By Proposition~\ref{full}
it can equivalently be computed on pairs with a \(\tau^+\)-saturated
base and a relatively \(\tau^+\)-saturated large model.
\subsection{$\fixnf$ and beauty transfer.}
Let \(G=(G_i(x,z,y_i))_{i<k}\) be a finite nonempty family of formulas.
In an elementary pair \((M,P)\) and for \(a\in M^z\), define for
\(m\ge1\)
\begin{align*}
 D(a)&=\inf_{u\in M^x}\max_{i<k}\sup_{b\in P^{y_i}}G_i(u,a,b),\\
 D_m(a)&=\sup_{\substack{b_{ij}\in P^{y_i}\\i<k,\ 1\le j\le m}}
   \inf_{u\in M^x}\max_{\substack{i<k\\1\le j\le m}}G_i(u,a,b_{ij}).
\end{align*}
Here the variables \(b_{ij}\) range independently over the indicated
sorts of \(P\); \(P^{y_i}\) denotes the product of those sorts in \(P\).
Both expressions are definable predicates in the pair language, and
\(a\) need not belong to \(P\).

\begin{lem}\label{uniform-estimate}
Assume that \(T\) has \(\fixnf\).
For every \(\delta>0\), there exists \(m\geq1\)
such that
\begin{equation}
D_m(a)\leq D(a)\leq D_m(a)+\delta \tag{2}    
\end{equation}

uniformly in all models of \(T_{\bp}\) and all \(a\).
\end{lem}

\begin{proof} We will truncate the formulas in $G$ by appropriate $r\in[0,1]$ and apply $\fixnf$ to the modified family of formulas. 
Fix $\delta>0$ and choose a finite partition of
$[0,1]$ with dyadic endpoints and intervals of
length at most $\delta/3$.
Let $R$ be the set of endpoints. Apply \(\fixnf\) at
tolerance \(\delta/3\) to the modified family
\(\{G_i(x,z,y_i)\bdot r:i<k,\ r\in R\}\), with \(z,y_i\) treated as
parameter variables. Let \(m\) be the resulting bound.
In a \(\tau^+\)-beautiful pair, fix \(a\in M^z\) and choose the least
\(r\in R\) with \(D_m(a)\le r\). A subfamily of at most \(m\) conditions
\(G_i(x,a,b)\le r\), \(b\in P^{y_i}\), can be included among the
\(km\) instances in the definition of \(D_m(a)\), repeating parameters
as necessary. Hence its joint infimum as a family of truncated
predicates is zero.
By \(\fixnf\), for every finite family of these conditions there is a
witness in \(M^x\) with all original formula values less than
\(r+\delta/3\). Compactness gives a type over \(P\cup\{a\}\) satisfying
\(G_i(x,a,b)\le r+\delta/3\) for every \(i<k\) and \(b\in P^{y_i}\).
Relative saturation realizes that type in \(M\). Consequently
\(D(a)\le r+\delta/3\le D_m(a)+2\delta/3\).
The opposite inequality holds for every pair by the definitions. For
fixed \(m\), (2) is a pair sentence upon taking the supremum over \(a\),
so it holds in every model of \(T_{\bp}\).
Uniform approximations of a finite family of definable predicates change
both \(D\) and \(D_m\) by at most the approximation error; applying the
formula case with a smaller tolerance gives the same assertion for them.
\end{proof}
Now we proceed to prove the equivalence between (i) and (iii) in \textbf{Theorem A}.
\begin{proof} \textbf{(i)$\Rightarrow$(iii)}:
Let \((M,P)\models T_{\bp}\) be \(\kk\)-saturated, then $P$ is 
\(\kk\)-saturated. Fix \(A\subseteq M\) with \(|A|<\kk\), a
finite tuple \(x\), and \(q\in\St_x(P\cup A)\). Extend \(q\) to
\(p\in\St_x(M)\). For each formula \(\varphi(x,z,y)\) and each tuple \(a\in A^z\), the
predicate \(b\mapsto\varphi^p(a,b)\) on \(M^y\) is definable over \(M\)
by stability. For each integer \(j\ge1\), choose a formula
\(\psi_j(y,c_j)\) with parameters \(c_j\) from \(M\) such that
\(\sup_{b\in M^y}|\varphi^p(a,b)-\psi_j(b,c_j)|<2^{-j-2}\).
The approximations and their parameters may depend on \(\varphi,a,j\).
Consider the conditions
\begin{equation}
  \sup_{y\in P}\Bigl(|\varphi(x,a,y)-\psi_j(y,c_j)|\bdot 2^{-j}\Bigr)=0
       \qquad (j\ge1).                                           \tag{3}
\end{equation}
The number of parameters appearing
in (3) is at most \(\max(\tau,|A|)<\kk\). Fix a finite subset of (3), consisting of the
conditions
\[
\sup_{y_i\in P}
|\varphi_i(x,a_i,y_i)-\psi_i(y_i,c_i)|
\leq 2^{-n_i},\qquad i<k.
\]
Let \(z=(u_i,w_i)_{i<k}\) be a tuple of variables
corresponding to the parameters \(a=(a_i,c_i)_{i<k}\),
and put
\[
G_i(x,z,y_i)=
|\varphi_i(x,u_i,y_i)-\psi_i(y_i,w_i)|
\bdot 2^{-n_i}.
\]
By consistency of \(p\), we have \(D_m(a)=0\) for
every \(m\geq1\). By Lemma~\ref{uniform-estimate},
\(D(a)=0\). Hence (3) is approximately finitely satisfiable
in \(M\) and, by saturation, is realized in \(M\).
Any realization of (3) realizes \(q\).\\
\textbf{(iii)$\Rightarrow$(i)}
Suppose \(\fixnf\) fails, witnessed by a fixed finite family
\(\Delta=(\varphi_i(x,y_i))_{i<k}\) and a fixed \(\eps>0\).
For each integer \(n\ge1\), choose a \(\tau^+\)-beautiful pair
\((M_n,P_n)\) and a finite family \(F_n\) of instances from \(\Delta\)
with parameters in \(P_n\), such that
\begin{equation}
 v_n(J)=0\quad (J\subseteq F_n,\ |J|\le n),\qquad
 v_n(F_n)\ge\eps,\qquad v_n(J)=v_{P_n}(J).
     \tag{4}
\end{equation}
This is possible by saturation of $P_n$. All the values are preserved in \(M_n\) by elementarity.

Let \(\U\) be a nonprincipal ultrafilter on
\(\mathbb N\), and let
\((M,P)=\prod_\U(M_n,P_n)\).

For each \(i<k\), put
\[
\Sigma_i=
\left\{
\varphi_i(x,[b_n]_\U):
b_n\in P_n^{y_i},\
\{n:\varphi_i(x,b_n)\in F_n\}\in\U
\right\},
\]
and let \(\Sigma=\bigcup_{i<k}\Sigma_i\).

By (4) and \L o\'s's theorem, every finite subset
of \(\Sigma\) has joint infimum zero.
By compactness, there exists \(p\in\St_x(P)\)
such that \(\sigma^p=0\) for every \(\sigma\in\Sigma\).

On the other hand, for every \(a=[a_n]_\U\in M^x\),
choose \(\sigma_n\in F_n\) with
\(\sigma_n(a_n)\geq\varepsilon\).
Since \(k\) is finite, for some \(i<k\) we have
\(\sigma_n=\varphi_i(x,b_n)\) for \(\U\)-almost all \(n\).
Extending \((b_n)\) arbitrarily on the remaining
indices, we obtain an instance \(\sigma\in\Sigma_i\)
with \(\sigma(a)\geq\varepsilon\).
So we have 
\(
\inf_{a\in M^x}\sup_{\sigma\in\Sigma}\sigma(a)
\geq\varepsilon.
\)

For each \(i<k\), choose a formula \(\psi_i(y_i,c_i)\), \(c_i\in P\),
approximating \(\varphi_i^p(y_i)\) within \(\eta=\eps/8\) on \(P\).
Put \(c=(c_i)_{i<k}\) and, writing \(z=(z_i)_{i<k}\) for variables
of the same sorts as \(c\), set
\(G_i(x,z,y_i)=|\varphi_i(x,y_i)-\psi_i(y_i,z_i)|\).
Use the predicates
from Section~\ref{forward}. Then
\begin{equation}
           D_m(c)\le\eta\quad\text{for all }m,\qquad
           D(c)\ge\eps-\eta.                                     \tag{5}
\end{equation}

Let \((M',P')\) be a sufficiently saturated
elementary extension of \((M,P)\). By elementarity,
the inequalities in (5) still hold in
\((M',P')\).

Since \(D_m(c)\leq\eta\) for every \(m\), by compactness
the conditions
\[
G_i(x,c,b)\leq\eta,\qquad i<k,\ b\in (P')^{y_i},
\]
are consistent. By beauty transfer and relative
saturation, these conditions are realized in \(M'\).
Hence \(D(c)\leq\eta\), contradicting (5).
\end{proof}
\medskip

\subsection{Definable finite projections of canonical bases}\label{cbproof}
Fix a finite set of formulas
$\Delta=\{\varphi_i(x,y_i):i<k\}$.
By stability and uniform definability of types,
for each $i<k$ there is a definable predicate
$d_i(y_i,z_i)$, where $z_i$ ranges over the
corresponding canonical parameter sort $Z_i$,
such that for every $M\models T$ and
$p\in S_x(M)$, there is a unique
$\operatorname{Cb}_i(p)\in Z_i(M)$ satisfying
\[
\varphi_i^p(b)
=
d_i(b,\operatorname{Cb}_i(p))
\]
for every $b\in M^{y_i}$. The canonical parameter sort $Z_i$ may be constructed from a countable product of sorts. 
Its metric is
\[
 \rho_i(z_i,z_i')=\sup_{b\in M^{y_i}}|d_i(b,z_i)-d_i(b,z_i')|.
\]
For $M\models T$ and $p\in S_x(M)$, write
\[
\operatorname{Cb}(p)
=
(\operatorname{Cb}_{\varphi}(p))_{\varphi(x,y)}.
\]
Given a finite set of formulas
$\Delta=\{\varphi_i(x,y_i):i<k\}$,
let
\[
K_\Delta(M)
=
\{(\operatorname{Cb}_i(p))_{i<k}:p\in S_x(M)\}
\subseteq \prod_{i<k} Z_i(M).
\]
Thus $K_\Delta(M)$ is obtained by restricting
the canonical bases of types in $S_x(M)$
to the coordinates given by $\Delta$.
We equip $\prod_{i<k} Z_i(M)$ with the maximum metric.
For \(z\in\prod_i Z_i(M)\), let
\[
 h_m(z)=\sup_{\substack{b_{ij}\in M^{y_i}\\i<k,\ 1\le j\le m}}
    \inf_{u\in M^x}\max_{\substack{i<k\\1\le j\le m}}
    |\varphi_i(u,b_{ij})-d_i(b_{ij},z_i)|.
\]
Each \(h_m\) is definable. The following identity holds in every model,
with the suprema in the middle taken over \(M\).
\begin{equation}
 \operatorname{dist}(z,K_\Delta(M))
 =\inf_{p\in\St_x(M)}\max_{i<k}\sup_{b\in M^{y_i}}
       |\varphi_i^p(b)-d_i(b,z_i)|
 =\sup_{m\ge1} h_m(z).                                                \tag{6}
\end{equation}
Definability in Theorem A(ii) means that the distance predicate in (6) is
uniformly definable over all models of $T$. The last equality in (6) follows by compactness. 

Here we prove the equivalence between (i) and (ii) in \textbf{Theorem A}.

\noindent\emph{Proof of (i) $\Rightarrow$ (ii).}

By Proposition~\ref{variants}, applied to the
definable predicates
\[
|\varphi_i(x,y_i)-d_i(y_i,z_i)|,\qquad i<k,
\]
in the metric imaginary expansion, for every
\(\varepsilon>0\) there is \(m\geq1\) such that
\[
\sup_{n\geq1}h_n(z)\leq h_m(z)+\varepsilon
\]
uniformly in \(M\models T\) and \(z\).
By (6), the distance predicate is definable.

\medskip
\noindent\emph{Proof of (ii) $\Rightarrow$ (i).}
Suppose that $\fixnf$ fails, and consider the models
$P_n$, their ultraproduct $P$, and the type
$p\in S_x(P)$ constructed in Section 4.1.

Since the construction of the canonical parameter
sorts commutes with ultraproducts, we may write
\[
z=(\operatorname{Cb}_i(p))_{i<k}
=[z_n]_{\mathcal U}.
\]
By definability of the distance predicate,
\[
\lim_{\mathcal U}
\operatorname{dist}(z_n,K_\Delta(P_n))=0.
\]
Hence we may choose $p_n\in S_x(P_n)$ such that
\[
\lim_{\mathcal U}\max_{i<k}
\rho_i(z_{n,i},\operatorname{Cb}_i(p_n))=0.
\]
By (4), for each \(n\) there is an instance
\(\sigma_n\in F_n\) such that
\(\sigma_n^{p_n}\geq\varepsilon\).
For some \(i<k\), we have
\(\sigma_n=\varphi_i(x,b_n)\) for \(\U\)-almost
all \(n\).
By the definition of \(\rho_i\),
\[
|\varphi_i^{p_n}(b_n)-d_i(b_n,z_{n,i})|
\leq
\rho_i(z_{n,i},\operatorname{Cb}_i(p_n)).
\]
Taking ultralimits, we obtain
\[
\varphi_i^p([b_n]_\U)
=
\lim_\U\varphi_i^{p_n}(b_n)
\geq\varepsilon,
\]
contradicting the construction of \(p\).

\qed

\subsection{Consequences for definable types}
This section proves the equivalence of (i), (ii) and (iii). Existence of saturated extensions and
Proposition~\ref{one} give both directions in the equivalence between (iii) and (iv).

\begin{cor}\label{strict}
Under the equivalent conditions of Theorem A, the space of types over
a model \(M\), under the canonical base map, is the inverse
limit of the definable \(K_\Delta\) under projections. Moreover, the projection maps are surjective in every model of $T$.
\end{cor}
\begin{proof}
By compactness and the definition of $K_
\Delta(M)$.
\end{proof}

\section{Keisler minimality}\label{minimal}
Keisler \cite[Theorem 7.10]{K} established
the equivalence between NFCP and minimality
in the continuous Keisler order.
Since our definition of NFCP is restricted
to families of formulas with a fixed tuple
of free variables, we verify that the same
characterization holds for $\fixnf$
in countable languages.

\begin{prop}\label{regul}
Let \(T\) be a complete theory in a countable language. Then $T$ has \(\fixnf\)
if and only if for every infinite cardinal \(\lambda\), every regular ultrafilter \(\D\)
on a set \(I\) of size \(\lambda\) and every \(M\models T\), the ultrapower
\(N=M^I/\D\) is \(\lambda^+\)-saturated.
\end{prop}

Note that the latter is an equivalence condition of Keisler-minimality. 
\begin{proof}
$(\Rightarrow)$
Let $(R_\alpha)_{\alpha<\lambda}$ regularize $\D$.
Fix a finite tuple \(x\).
We will show that for any \(A\subseteq N=M^I/\D\)
of size at most \(\lambda\), any type
\(q\in\St_x(A)\) is realized in \(N\).

Extend \(q\) to some \(p\in\St_x(N)\).
\(T\) is stable by Proposition~\ref{nfcp implies stable},
hence \(p\) is uniformly definable.
Enumerate a dense family of formulas
\((\varphi_j(x,y_j))_{j\geq1}\).
For every \(r\geq j\), choose a formula
\(\psi_{jr}(y_j,c_{jr})\) approximating the definition
of \(\varphi_j^p\) over \(N\) with uniform error
less than \(2^{-r-2}\).
Fix representatives for all parameters.

For each \(n\geq1\), apply \(\fixnf\) with tolerance
\(2^{-n}\) to the family of formulas
\[
G_{jr}(x,y_j,w_{jr})
=
|\varphi_j(x,y_j)-\psi_{jr}(y_j,w_{jr})|
\bdot 2^{-r},
\qquad 1\leq j\leq r\leq n,
\]
where \(w_{jr}\) is a tuple of variables of the
same sorts as \(c_{jr}\).
Let \(m_n\) be the resulting bound.

Let
\[
Q_n(c)=
\sup_{(b_{jrt})}\inf_x
\max_{\substack{1\leq j\leq r\leq n\\
                 1\leq t\leq m_n}}
\min\left\{1,2^r
|\varphi_j(x,b_{jrt})
-\psi_{jr}(b_{jrt},c_{jr})|\right\},
\]
where \(c=(c_{jr})_{1\leq j\leq r\leq n}\)
and each \(b_{jrt}\) ranges over the sorts of \(y_j\).

By the choice of \(\psi_{jr}\), we have
\(Q_n^N(c)\leq 1/4\).
By \L o\'s's theorem,
\[
U_n:=\{i\in I:Q_n^M(c(i))<1/2\}\in\D,
\]
where \(c(i)\) denotes the chosen representative
of \(c\) at \(i\).

For each \(i\in U_n\), every family consisting of
at most \(m_n\) instances of each
\(G_{jr}(x,y_j,c_{jr}(i))\),
with \(1\leq j\leq r\leq n\),
is satisfiable in \(M\).

Choose an injection \(\iota:A\to\lambda\)
and fix a representative \((a(i))_{i\in I}\)
for every \(a\in A\).
For each \(i\in I\), put
\[
A_i=\{a(i):a\in A,\ i\in R_{\iota(a)}\}
\]
and
\[
k(i)=|\{\alpha<\lambda:i\in R_\alpha\}|.
\]
By regularity of \(\D\), \(k(i)<\omega\) for
every \(i\in I\), and
\[
\{i\in I:k(i)\geq n\}\in\D
\]
for every \(n\geq1\).

Let \(n(i)\) be the largest integer \(n\leq k(i)\)
such that \(i\in U_1\cap\cdots\cap U_n\),
allowing \(n=0\).
Then
\[
\{i\in I:n(i)\geq n\}
=
\{i\in I:k(i)\geq n\}
\cap\bigcap_{l=1}^{n}U_l
\in\D
\]
for every \(n\geq1\).

For each \(i\in I\) with \(s=n(i)>0\), consider
the finite family of formula instances
\[
\mathcal F_i=
\{G_{jr}(x,b,c_{jr}(i)):
1\leq j\leq r\leq s,\ b\in A_i^{y_j}\}.
\]

Since \(i\in U_s\), every subfamily of
\(\mathcal F_i\) of cardinality at most \(m_s\)
is satisfiable in \(M\).
Applying \(\fixnf\) in \(M\), choose \(u_i\in M^x\)
such that
\[
\max_{\theta\in\mathcal F_i}\theta(u_i)
<2^{1-s}.
\]
If \(\mathcal F_i\) is empty or \(n(i)=0\),
choose any \(u_i\in M^x\).

Put \(u=[(u_i)_{i\in I}]_\D\in N^x\).
Fix \(j\leq r\) and \(b\in A^{y_j}\).
Since
\[
\{i\in I:n(i)\geq r,\ b(i)\in A_i^{y_j}\}
\in\D
\]
and \(n(i)\) tends to infinity modulo \(\D\),
by \L o\'s's theorem we have
\[
G_{jr}(u,b,c_{jr})=0.
\]
In particular,
\[
|\varphi_j(u,b)-\psi_{jr}(b,c_{jr})|
\leq 2^{-r}.
\]
Letting \(r\to\infty\), we obtain
\[
\varphi_j(u,b)=\varphi_j^p(b).
\]
By density of the family of formulas,
\(u\) realizes \(q\).

$(\Leftarrow)$
By \cite[Theorem 7.10]{K}, \(T\) has NFCP,
which in particular implies \(\fixnf\).
\end{proof}

\section{Definability of \texorpdfstring{$E_\infty$}{E-infinity}}\label{elim}
Fix a formula \(\varphi(x,y)\). In each \(M\models T\) and for each
\(b\in M^y\), define, for integers \(n\ge2\),
\begin{gather*}
 E_n(b)=\sup_{a_1,\ldots,a_n\in M^x}
   \min\left\{\min_{1\le i<j\le n}d(a_i,a_j),
                 \min_{1\le i\le n}(1-\varphi(a_i,b))\right\},\\
 E_\infty(b)=\inf_{n\ge2}E_n(b).
\end{gather*}
These are the predicates of \cite[Def.~54]{J}. In particular, \(E_n(b)\)
is nonincreasing in \(n\). For \(r>0\), points witnessing level \(r\)
are tuples with pairwise distance at least \(r\) and formula value at
most \(1-r\).

\begin{prop}
If \(T\) has \(\fixnf\), then for every formula \(\varphi(x,y)\),
\(E_n(b)\) converges to \(E_\infty(b)\) uniformly over all models
\(M\models T\) and all \(b\in M^y\). In particular, \(E_\infty\) is
a definable predicate.
\end{prop}

\begin{proof}
Fix a dyadic number $0<\eta<1/4$ and choose a finite
partition of $[0,1]$ with dyadic endpoints and
intervals of length at most $\eta$.
Let $R$ be the set of endpoints. For each \(r\in R\), consider the
three predicates
\[
 \varphi(x,y)\bdot(1-r),\qquad r\bdot d(x,u),\qquad
 (r-\eta)_+\bdot d(x,v),
\]
where \(u,v\) are parameter variables of the same sorts as \(x\).
Apply \(\fixnf\) to this finite family at tolerance \(\eta\) and let
\(m\ge1\) be the resulting bound, independent of \(M,b,r\).
Fix \(M\models T\) and \(b\in M^y\). If \(E_{m+1}(b)\le4\eta\),
then \(E_{m+1}(b)-E_\infty(b)\le4\eta\) immediately. Otherwise choose
\(r\in R\) with \(E_{m+1}(b)-2\eta<r<E_{m+1}(b)\). Choose
\(a_1,\ldots,a_{m+1}\in M^x\) witnessing level \(r\).

For each \(\ell\ge0\), we construct \(c_1,\ldots,c_\ell\in M^x\) satisfying
\begin{align*}
 \varphi(c_j,b)&\le1-r+\eta &&(1\le j\le\ell),\\
 d(c_j,a_i)&\ge r-\eta &&(1\le j\le\ell,\ 1\le i\le m+1),\\
 d(c_j,c_k)&\ge r-2\eta &&(1\le j<k\le\ell).
\end{align*}
\emph{Base case.} For \(\ell=0\) the assertions are trivial.

\emph{Inductive hypothesis.} Suppose that \(c_1,\ldots,c_\ell\)
satisfy above inequalities.

\emph{Inductive step.} Consider the following conditions in \(x\):
\[
 \varphi(x,b)\le1-r,\quad d(x,a_i)\ge r\ (1\le i\le m+1),\quad
 d(x,c_j)\ge r-\eta\ (1\le j\le\ell).
\]
A subfamily of at most \(m\) conditions omits at least one condition
\(d(x,a_i)\ge r\). The corresponding \(a_i\) realizes the subfamily:
its formula value is at most \(1-r\), its distance from each other
\(a_k\) is at least \(r\), and its distance from every \(c_j\) is at
least \(r-\eta\) by the inductive hypothesis.
By \(\fixnf\), the full family of corresponding predicates therefore
admits a tuple \(c_{\ell+1}\in M^x\) on which every predicate has value
less than \(\eta\). In particular,
\begin{align*}
 \varphi(c_{\ell+1},b)&\le1-r+\eta,\\
 d(c_{\ell+1},a_i)&\ge r-\eta &&(1\le i\le m+1),\\
 d(c_{\ell+1},c_j)&\ge r-2\eta &&(1\le j\le\ell).
\end{align*}
This completes the induction. The same error is used at every step,
so it does not increase with \(\ell\).

For each \(n\ge2\), taking \(\ell=n\) gives \(E_n(b)\ge r-2\eta\).
Consequently \(0\le E_{m+1}(b)-E_\infty(b)\le4\eta\). Since \(m\)
depends only on \(\varphi,\eta\), and \(\eta\) was arbitrary, the
convergence is uniform. 
\end{proof}
\begin{rem}[The necessity of imaginary sorts]
Definability of \(E_\infty\) in real sorts alone does not imply
\(\fixnf\), even under stability. Let \(M\) be a discrete structure in
the language \(\{E,F\}\) with equivalence relations \(F\subseteq E\).
For each positive integer \(n\), there are infinitely many \(E\)-classes
containing exactly \(n\) distinct \(F\)-classes. Every \(F\)-class is infinite.

Equivalently, one may start with a discrete equivalence-relation structure
having infinitely many classes of each finite size and replace each element
by an infinite \(F\)-class, retaining the original relation on the quotient.

The theory \(T=\Th(M)\) is \(\omega\)-stable. Let \(A\) be a countable
set in a sufficiently saturated model of \(T\). By back-and-forth, the
type over \(A\) of an element \(a\notin A\) is determined by:
\begin{enumerate}[label=\textup{(\roman*)}]
\item the \(E\)-class of \(a\), if it intersects \(A\), and otherwise
      the number of \(F\)-classes it contains (finite or infinite);
\item the \(F\)-class of \(a\), if it intersects \(A\), or the condition
      that it is disjoint from \(A\).
\end{enumerate}
There are only countably many such possibilities, and only countably many
types realized by elements of \(A\).

Nevertheless, the theory fails \(\fixnf\). Choose representatives
\(b_1,\ldots,b_n\) for the \(F\)-classes of an \(E\)-class containing
exactly \(n\) of them. The family
\(\{E(x,b_i)\wedge\neg F(x,b_i):1\le i\le n\}\) is inconsistent, while
every proper subfamily is satisfiable, and \(n\) is arbitrary.

In any model \(M'\models T\), if \(B\subseteq M'\) is a finite set, then
\(\operatorname{acl}(B)\cap M'=B\): every permutation within an
\(F\)-class fixing \(B\) is an automorphism. In particular a tuple with
a coordinate outside \(B\) has infinitely many realizations of its type
over \(B\) in \(M'\), at mutual distance one for the maximum metric. Fix \(\varphi(x,y)\) and \(n\ge2\) with \(n>|y|^{|x|}\), where
\(|x|,|y|\) are the lengths of the tuples. Fix \(M'\models T\) and
\(b\in (M')^y\). If \(E_n(b)>0\), choose \(0<r<E_n(b)\). Among \(n\) tuples witnessing
level \(r\), one must have a coordinate outside the entries of \(b\).
Its type over \(b\) therefore has infinitely many realizations at mutual
distance one, all satisfying \(\varphi(x,b)\le1-r\). Hence
\(E_\infty(b)\ge r\) and, letting \(r\) increase to \(E_n(b)\),
\(E_n(b)=E_\infty(b)\). The same equality is immediate if \(E_n(b)=0\).
The bound on \(n\) is uniform.
Define a pseudometric on the original sort by
\[
 \rho_F(a,b)=\begin{cases}0,& F(a,b),\\1,&\neg F(a,b).\end{cases}
\]
The metric quotient is \(M'/F\). The relation induced by \(E\) on this
quotient has arbitrarily large finite classes. If \(b\) belongs to a
quotient class of size \(n\) and \(\varphi(x,b)\) is the zero-one
predicate expressing membership in that class, then \(E_j(b)=1\) for
\(2\le j\le n\) and \(E_j(b)=0\) for \(j>n\). Thus uniform convergence
fails in this quotient.
\end{rem}

\subsection{Definable pseudometrics}\label{packconv}
Let \(Y\) be a finite product of real sorts and \(d\) a bounded pseudometric
on its domain in a model. For every integer \(m\ge2\), write
\[
  a_m(Y,d)=\sup_{u_1,\ldots,u_m\in Y}\min_{1\le j<l\le m}d(u_j,u_l),
  \qquad a(Y,d)=\inf_{m\ge2}a_m(Y,d).
\]
Here and below \(Y\) denotes both the tuple of sorts and its domain in the
model under consideration. The quantity \(a(Y,d)\) measures separation
in arbitrarily large finite subsets, not necessarily in an infinite sequence
in the model. When \(d\) is normalized and definable, the completed
quotient of \(Y\) by \(d=0\) is the sort \(Y_d\) introduced in Section~2.

\begin{theorem}\label{packthm}
Let \(T\) be a complete stable continuous theory. The following are equivalent.
\begin{enumerate}[label=\textup{(\alph*)}]
\item \(T\) has \(\fixnf\).
\item For every quotient sort \(Y_d\), where \(Y\) is a finite product of
real sorts and \(d\) is a parameter-free definable pseudometric,
\(E_\infty\) is definable for every formula \(\varphi(x,y)\) with \(x\)
in \(Y_d\) and \(y\) in real sorts.
\item For every parameter-free definable family \(d_z(u,v)\) of
\([0,1]\)-valued pseudometrics on a fixed finite product of real sorts
\(Y\), with \(z\) also in real sorts, \(a(Y,d_z)\) is a definable predicate
of \(z\).
\end{enumerate}
Moreover, if these conditions hold, then \(E_\infty\) is definable for
every formula in the usual metric imaginary expansion.
\end{theorem}

\begin{proof}[Proof of (a) \(\Rightarrow\) (b) \(\Rightarrow\) (c)]
\emph{(a) \(\Rightarrow\) (b).}
By the discussion of metric imaginary sorts in Section~2, \(\fixnf\) is preserved in the metric imaginary
expansion. The preceding proposition applies there, proving (b) as well
as the last assertion of the theorem.

\emph{(b) \(\Rightarrow\) (c).}
Fix a family \(d_z(u,v)\) as in (c), and denote the domain of the tuple
\(z\) by \(Z\). All constructions below are uniform in the model of \(T\).
Define a pseudometric on \(Z\times Y\) by
\[
 D((z,u),(z',u'))=\sup_{v\in Y}|d_z(u,v)-d_{z'}(u',v)|.
\]
It is the supremum metric on the functions \(v\mapsto d_z(u,v)\),
so it is a parameter-free definable pseudometric. Let \(W\) be the
completion of its metric quotient, and write \([z,u]\in W\) for the
image of \((z,u)\). For each fixed \(z\in Z\), put
\(Y_z=\{[z,u]:u\in Y\}\subseteq W\). For \(u,u'\in Y\),
\[
 d_W([z,u],[z,u'])=\sup_{v\in Y}|d_z(u,v)-d_z(u',v)|=d_z(u,u').
\]
The last equality follows from the triangle inequality and evaluation at
\(v=u\). Thus \(Y_z\) is isometric to the metric quotient of \((Y,d_z)\)
(not necessarily complete). In particular, for every \(m\geq2\),
\[
a_m(Y_z,d_W)=a_m(Y,d_z).
\]

For \(w\in W\) and \(z\in Z\), put
\(b(w,z)=\inf_{u\in Y}d_W(w,[z,u])\). For every integer \(l\ge1\), let
\(\theta_l(w,z)=\min(1,l b(w,z))\) and write \(E_\infty^{\theta_l}(z)\)
for the corresponding predicate on \(Z\), using the metric of \(W\).
The assumption (b) extends from formulas to definable predicates:
if two predicates differ uniformly by at most \(\delta\), their \(E_n\)
and hence their \(E_\infty\) differ uniformly by at most \(\delta\).
Consequently each \(E_\infty^{\theta_l}\) is definable.
We claim that
\[
 a(Y,d_z)\le E_\infty^{\theta_l}(z)\le a(Y,d_z)+2/l.
\]
The first inequality follows from
\(\theta_l(w,z)=0\) for every \(w\in Y_z\). For the upper bound, fix any
\(0<r<E_\infty^{\theta_l}(z)\). For every \(m\ge2\) there exist
\(w_1,\ldots,w_m\in W\) with pairwise distance at least \(r\) and
\(\theta_l(w_j,z)\le1-r\) for \(1\le j\le m\). Thus
\(b(w_j,z)\le(1-r)/l<1/l\). Choose \(u_j\in Y\) with
\(d_W(w_j,[z,u_j])<1/l\). The triangle inequality gives
\(d_z(u_j,u_k)\ge r-2/l\) for all \(j<k\). Since \(m\) is arbitrary,
\(a(Y,d_z)\ge r-2/l\). Let \(r\) increase to
\(E_\infty^{\theta_l}(z)\); the case where this value is zero is immediate.
The claimed estimate is independent of \(z\) and of the model.
Hence \(a(Y,d_z)\) is the uniform limit of the definable predicates
\(E_\infty^{\theta_l}\). These predicates are definable in \(L\), since
quantifiers over \(W\) can be replaced by
quantifiers over the dense image of \(Z\times Y\)
under the quotient map.
This proves (c).
\end{proof}

For any family in (c), \(a_m(Y,d_z)\) is a definable predicate of \(z\).
On the compact type space \(\St_z(\varnothing)\), these predicates decrease
pointwise to the definable predicate \(a(Y,d_z)\). Dini's theorem therefore
gives uniform convergence over all models and parameter tuples.

\subsection{Iterated separation of formula instances}\label{iteration}

We now turn to the implication (c) $\Rightarrow$ (a).
The following construction is motivated by the
definition of $E_\infty$: we recursively combine
\textbf{formula-value constraints} with \textbf{metric separation}. \\
Fix a finite nonempty family \((g_i(x,y_i))_{i<k}\) of \([0,1]\)-valued
formulas. In a model \(M\models T\), write \(X=M^x\) and \(Y_i=M^{y_i}\).
For \(i<k\) and \(u\in Y_i\), define
\begin{equation*}
    \begin{aligned}
        g_{iu}:X & \to[0,1] \\
        a & \mapsto g_i(a,u)
    \end{aligned}
\end{equation*}
In the following definitions, \(f\) ranges over
bounded nonnegative real-valued functions on \(X\), products and absolute
values of functions are pointwise, and \(u,v\in Y_i\).
Define \(N_h\) and \(d^h_{i,f}\) recursively for integers \(h\ge0\) by
\begin{equation}
 \begin{split}
 N_0(f)&=\sup_{a\in X}f(a),\\
 d^h_{i,f}(u,v)&=N_h\bigl(f\,|g_{iu}-g_{iv}|\bigr),\\
 N_{h+1}(f)&=\max_{i<k}a(Y_i,d^h_{i,f}).
 \end{split}                                                     \tag{7}
\end{equation}
The elementary properties of this iteration are the key to the converse.

\begin{lem}\label{iterationlemma}
For each \(h\ge0\), the functional \(N_h\) is monotone, positively
homogeneous, subadditive, and bounded by the supremum norm. For any
bounded nonnegative functions \(f,f'\) on \(X\), it satisfies
\begin{equation}
                  N_h(f\vee f')=N_h(f)\vee N_h(f').                \tag{8}
\end{equation}
Each \(d^h_{i,f}\) is a pseudometric. Under (c), for every
\([0,1]\)-valued definable family \(f_z(x)\) in real sorts,
\(N_h(f_z)\) is uniformly definable in \(z\).
\end{lem}
\begin{proof}
First let \(Y\) be any nonempty set and \(d,e\) bounded pseudometrics
on \(Y\). With sums and maxima taken pointwise,
\[
 a(Y,d+e)\le a(Y,d)+a(Y,e),\qquad
 a(Y,d\vee e)=a(Y,d)\vee a(Y,e).
\]
Indeed, fix \(s>a(Y,d)\) and \(t>a(Y,e)\). If there are arbitrarily
large finite sets with pairwise \((d+e)\)-distances above \(s+t\),
color each pair according to whether \(d>s\) or \(e>t\), breaking ties
arbitrarily. The finite Ramsey theorem yields arbitrarily large
homogeneous sets in one color, a contradiction. Letting \(s,t\) decrease
to their respective infima proves the first inequality. The upper bound
for \(d\vee e\) follows by the same argument at threshold \(\max(s,t)\),
and monotonicity gives the reverse inequality.

\emph{Base case.} For \(h=0\), all the asserted properties of \(N_0\)
follow from the supremum, including uniform definability of \(N_0(f_z)\).

\emph{Inductive hypothesis.} Suppose \(N_h\) has the asserted algebraic
properties and the bound by the supremum norm, and under (c) suppose
\(N_h(f_z)\) is uniformly definable for every such family.

\emph{Inductive step.} Symmetry and vanishing on the diagonal for
\(d^h_{i,f}\) are immediate. The pointwise triangle inequality, monotonicity
and subadditivity give
\[
 d^h_{i,f}(u,w)\le N_h(f|g_{iu}-g_{iv}|+f|g_{iv}-g_{iw}|)
 \le d^h_{i,f}(u,v)+d^h_{i,f}(v,w).
\]
Thus \(d^h_{i,f}\) is a pseudometric. The inductive hypothesis gives
\[
 d^h_{i,f+f'}\le d^h_{i,f}+d^h_{i,f'},\qquad
 d^h_{i,f\vee f'}=d^h_{i,f}\vee d^h_{i,f'}.
\]
The two assertions about \(a\) yield subadditivity and (8) for \(N_{h+1}\)
after taking the maximum over \(i<k\). Monotonicity, positive homogeneity
and the supremum norm bound follow directly from (7).
Assume (c) and let \(f_z(x)\) be a \([0,1]\)-valued definable family
in real sorts. Apply the inductive hypothesis to the family of functions
\(a\mapsto f_z(a)|g_i(a,u)-g_i(a,v)|\), with the parameter tuple
\((z,u,v)\), \(u,v\in Y_i\). It follows that \(d^h_{i,f_z}(u,v)\) is
uniformly definable in \((z,u,v)\) and has values in \([0,1]\).
For each \(z\) it is a pseudometric by the preceding argument. Condition (c)
then gives definability of \(a(Y_i,d^h_{i,f_z})\) in \(z\); taking the
finite maximum over \(i<k\) gives definability of \(N_{h+1}(f_z)\).
Any fixed definitional parameters may be absorbed into \(z\).
This completes the induction.
\end{proof}

The idea of the next lemma is to obtain a binary tree from the separation
measured by \(N_h\). If \(N_{h+1}(f)>3/4\), one formula instance has both
a low-value and a high-value restriction of \(f\) for which the bound
\(N_h>3/4\) persists. Iteration gives a tree with finitely satisfiable
branches separated by a fixed truth-value gap; stability bounds its depth.

\begin{lem}\label{splitbound}
If \(T\) is stable, there is \(H\ge1\) depending only on the finite family \((g_i(x,y_i))_{i<k}\) such that \(N_H(1)\le 3/4\) in every model.
\end{lem}
\begin{proof}
Let \(L:[0,1]\to[0,1]\) be one on \([0,1/4]\), zero on \([1/3,1]\),
and linear between these intervals, and put \(U(t)=L(1-t)\) for
\(t\in[0,1]\). For a function \(g:X\to[0,1]\), \(L(g)\) and \(U(g)\)
mean composition with \(g\). For \(0\le f\le1\) and
\(N_{h+1}(f)>3/4\), there exist \(i<k\) and \(u_1,u_2,u_3\in Y_i\)
with \(d^h_{i,f}(u_j,u_l)>3/4\) whenever \(j\ne l\). Write
\(g_j=g_{iu_j}\) for \(j=1,2,3\). For any two of these functions,
say \(g,g'\), one has pointwise
\[
 f|g-g'|\le (3/4)\vee
       (f\wedge L(g)\wedge U(g'))\vee(f\wedge U(g)\wedge L(g')).
\]
Indeed, \(|g-g'|>3/4\) forces one value to be below \(1/4\) and the
other above \(3/4\). By (8), one of the last two terms has \(N_h>3/4\).
By monotonicity, for each pair of distinct indices \(j,l\), either
\[
 N_h(f\wedge L(g_j))>3/4,\qquad N_h(f\wedge U(g_l))>3/4,
\]
or the same inequalities with \(j,l\) interchanged. Each of the three functions satisfies at least one of the two inequalities
\(N_h(f\wedge L(g_j))>3/4\) and \(N_h(f\wedge U(g_j))>3/4\).
If none satisfied both, two would satisfy only the same inequality,
contradicting the conclusion for that pair. Thus some \(g_j\) satisfies
both inequalities.

Suppose \(N_H(1)>3/4\).
We construct a binary tree of depth \(H\).
Put \(f_\varnothing=1\).

For each \(s\in2^{<H}\), assuming
\[
N_{H-|s|}(f_s)>3/4,
\]
choose an instance \(g_s=g_{i_s}(x,u_s)\)
by the preceding argument, and put
\[
f_{s^\frown0}=f_s\wedge L(g_s),
\qquad
f_{s^\frown1}=f_s\wedge U(g_s).
\]
Then
\[
N_{H-|s|-1}(f_{s^\frown j})>3/4,
\qquad j=0,1.
\]

For every \(s\in2^H\), we have
\(N_0(f_s)=\sup_x f_s(x)>3/4\).
Hence the conditions along each branch, given by
\(g_s(x)\leq1/3\) or \(g_s(x)\geq2/3\),
are jointly satisfiable.
Suppose no such uniform bound \(H\) exists. Since only finitely many formulas are involved, compactness together with successive application of infinite pigeonhole principle yields an infinite binary tree of such instances. 
In a countable reduct containing the formulas $(g_i(x,y_i))_{i<k}$ choose a separable model
containing all node parameters. The reduct is stable, since every
finite order pattern in it transfers to the original theory.
Each infinite branch determines a consistent partial type and hence has
a complete extension over that model. For any two distinct branches,
the first node at which they diverge provides an instance \(g_i(x,u)\)
whose values in their types differ by at least \(1/3\). Thus, the tuples
of definitions of the \(g_i\), indexed by these complete types, are
pairwise separated by at least \(1/3\) in the maximum of the supremum
norms on their parameter domains. 
This is impossible, since definable predicates
over a separable model in a countable language
form a separable space under the supremum norm.
Indeed, one may approximate them uniformly
by formulas with parameters from countable dense subsets
of the corresponding sorts.
\end{proof}

\begin{proof}[Proof of Theorem~\ref{packthm}, (c) \(\Rightarrow\) (a)]
Fix a finite set of formulas \(\Delta=(\varphi_i(x,y_i))_{i<k}\) and
a dyadic number $0<\eps\leq1$. For each \(i<k\), let \(g_i(x,y_i)\) be the continuous
cutoff of \(\varphi_i(x,y_i)\) which is zero at values  \(\leq \eps/2\),
one at values \(\geq \eps\), and linear between them. Put
\(q_i(x,y_i)=(1-2\varphi_i(x,y_i)/\eps)_+\), so \(q_i g_i=0\)
pointwise. For \(M\models T\) and a finite family \(F\) of instances
from \(\Delta\), if \(\sigma=\varphi_i(x,b)\in F\), write
\(g_\sigma=g_i(\cdot,b)\), \(q_\sigma=q_i(\cdot,b)\).
For \(J\subseteq F\), put \(f_J=\bigwedge_{\sigma\in J}q_\sigma\),
with \(f_\varnothing=1\). We abbreviate \(v_M(J)\) by \(v(J)\).
If \(v(F)\ge\eps\), then for each \(a\in M^x\) some \(\sigma\in F\)
has \(\sigma(a)\ge\eps\), hence \(g_\sigma(a)=1\). Thus for every
bounded nonnegative function \(f\) on \(M^x\),
\begin{equation}
           f=\bigvee_{\sigma\in F}f g_\sigma,\qquad
           N_h(f)=\max_{\sigma\in F}N_h(fg_\sigma).                \tag{9}
\end{equation}
The second equality uses (8) and finiteness of \(F\).

Choose \(H\) as in Lemma~\ref{splitbound} and
take \(\delta=1/(8H)\).

We define \(b_h\) by downward induction,
starting with \(b_H=0\).
Suppose \(b_{h+1}\) is given.
As \(\Delta\) is finite, the functions \(f_J\)
with \(|J|\leq b_{h+1}\) form finitely many
definable families.

By Lemma~\ref{iterationlemma}, the corresponding
pseudometrics are definable.
By (c) and Dini's theorem, there is \(m_h\geq2\)
such that
\[
a_{m_h}(Y_i,d^h_{i,f_J})
\leq
a(Y_i,d^h_{i,f_J})+\delta
\]
for every \(i<k\) and every \(J\) with
\(|J|\leq b_{h+1}\), uniformly in all models
and parameters.

Let \(b_h=b_{h+1}+km_h\).

Suppose that \(v(F)\ge\eps\) and \(v(J)=0\) for \(|J|\le b_0\).
We claim inductively that
\begin{equation}
          N_h(f_J)\ge1-h\delta\qquad (|J|\le b_h).                 \tag{10}
\end{equation}
\emph{Base case.} For \(h=0\), if \(|J|\le b_0\), the zero joint
infimum of the formulas in \(J\) gives \(\sup_{a\in M^x}f_J(a)=1\),
so \(N_0(f_J)=1\).

\emph{Inductive hypothesis.} Suppose (10) holds for some \(0\le h<H\).

\emph{Inductive step.} Fix \(J\subseteq F\) with \(|J|\le b_{h+1}\).
Choose \(km_h\) instances \(\sigma_1,\ldots,\sigma_{km_h}\) successively
as follows. At step \(l\), for \(1\le l\le km_h\), set
\(J_l=J\cup\{\sigma_j:1\le j<l\}\). Then
\(|J_l|\le b_{h+1}+l-1\le b_h\), so by (10)
\(N_h(f_{J_l})\ge1-h\delta\). By (9) there is \(\sigma_l\in F\)
with \(N_h(f_{J_l}g_{\sigma_l})\ge1-h\delta\).
For \(j<l\) one has
\[
      f_{J_l}g_{\sigma_l}
           \le f_J\,|g_{\sigma_l}-g_{\sigma_j}|,
\]
since \(f_{J_l}>0\) forces \(g_{\sigma_j}=0\). Hence monotonicity gives
\(N_h(f_J|g_{\sigma_l}-g_{\sigma_j}|)\ge1-h\delta>0\).
In particular the chosen instances are distinct. By the pigeonhole
principle, at least \(m_h\) of them share an index \(i<k\). Write their
parameters as \(u_1,\ldots,u_{m_h}\in Y_i\). Then for every
\(1\le j<l\le m_h\),
\(d^h_{i,f_J}(u_j,u_l)\ge1-h\delta\). Consequently
\[
 N_{h+1}(f_J)\ge a(Y_i,d^h_{i,f_J})
 \ge a_{m_h}(Y_i,d^h_{i,f_J})-\delta
 \ge1-(h+1)\delta.
\]
This completes the induction.
Finally \(N_H(1)\ge7/8\), contradicting Lemma~\ref{splitbound}.
This proves \(\fixnf\) with \(m=b_0\), independent of \(F\) and its size.
\end{proof}

\subsection{The entropy-based approach}

Our initial approach to formulating elimination of
$\exists^\infty$ in continuous logic was motivated by
the notion of total boundedness as a metric analogue
of finiteness.

Recall that a metric space is totally bounded if and
only if, for every $\delta>0$, the cardinalities of
its finite $\delta$-separated subsets are bounded.
It is therefore natural to ask whether, for every
formula $\varphi(x,y)$ and every $\delta>0$, the
finite $\delta$-packing numbers of the zero sets
of $\varphi(x,b)$ admit a uniform bound as $b$ varies.

Let
\(
\varphi(x;z):=|\mu(x)-\mu(z)|,
\)
where $x,z$ range over the sort of measurable sets, and fix
$\delta=\frac12.$

Let \(\mathcal B\) be a model of APA. For $c\in \mathcal B$, the entropy number
\[
\#^{ent}_{\ge \delta}\{\varphi(x;c)=0\}
=
\#^{ent}_{\ge \delta}\{|\mu(x)-\mu(c)|=0\}
\]
is the maximal size $N$ of a family $A_1,\dots,A_N\in\mathcal B$ such that
\begin{itemize}
    \item $\mu(A_i)=\mu(c)$ for all $1\le i\le N$;
    \item $\mu(A_i\Delta A_j)\ge \delta$ for all $1\le i<j\le N$.
\end{itemize}

We prove two claims.

\medskip
\noindent\textbf{Claim 1.}
For every fixed $m\ge 2$, if $c_m\in\mathcal B$ satisfies
\(
\mu(c_m)=\frac12-\frac{1}{2^m},
\)
then
\[
\#^{ent}_{\ge 1/2}\{|\mu(x)-\mu(c_m)|=0\}\le 2^{2m-2}.
\]

\smallskip
\noindent\emph{Proof of Claim 1.}
Fix $m\geq 2$. For each $N>m$, let $P_{2^N}$ be
the finite probability algebra with $2^N$ atoms
of equal measure.

Given $A_1,\ldots,A_s\in P_{2^N}$, put
\[
p=\frac{1}{s}\sum_{i=1}^s\mu(A_i).
\]
By counting the number of sets containing each atom
and applying the Cauchy--Schwarz inequality, we obtain
\[
\sum_{i<j}\mu(A_i\triangle A_j)
\leq s^2p(1-p).
\]
Since this inequality holds for every finite family,
it is preserved under ultraproducts.

Let $\mathcal U$ be a nonprincipal ultrafilter on
$\mathbb N$. The ultraproduct
$\prod_{\mathcal U}P_{2^N}$ is atomless and hence
a model of APA. By completeness, the same inequality
holds in every model of APA.

Now suppose that
\[
\mu(A_i)=\frac12-\frac{1}{2^m},
\qquad
\mu(A_i\triangle A_j)\geq\frac12
\quad (i<j).
\]
It follows that
\[
\frac{s(s-1)}4
\leq s^2\left(\frac14-\frac{1}{2^{2m}}\right),
\]
and hence $s\leq 2^{2m-2}$, as required.
\hfill $\Box$

\medskip
\noindent\textbf{Claim 2.}
There exists a sequence $(c_n)_{n\in\omega}\subseteq\mathcal B$ such that
\[
\#^{ent}_{\ge 1/2}\{|\mu(x)-\mu(c_n)|=0\}\ge 2^n-1
\qquad\text{for all }n\ge 1.
\]
In particular,
\(
\#^{ent}_{\ge 1/2}\{|\mu(x)-\mu(c_n)|=0\}\longrightarrow\infty.
\)

\smallskip
\noindent\emph{Proof of Claim 2.}
We use Hadamard matrices.

Define recursively a family $(H_n)_{n\ge 1}$ by
\[
H_1=
\begin{bmatrix}
1&1\\
1&-1
\end{bmatrix},
\qquad
H_{n+1}=
\begin{bmatrix}
H_n&H_n\\
H_n&-H_n
\end{bmatrix}.
\]
Then $H_n$ is a Hadamard matrix of order $2^n\times 2^n$:
its entries are $\pm1$, and distinct rows are orthogonal.

From the recursive construction, the first row of $H_n$ consists entirely of $1$'s, and every other row has exactly $2^{n-1}$ entries equal to $1$ and $2^{n-1}$ entries equal to $-1$.
Moreover, any two distinct non-first rows agree in exactly $2^{n-1}$ positions and disagree in exactly $2^{n-1}$ positions.

For each $n\ge 1$ and each $2\le i\le 2^n$, define
\(
A_{n,i}=\{\, j\in [2^n] : (H_n)_{i,j}=1 \,\}\setminus\{1\}.
\)
Since the first column of $H_n$ also consists entirely of $1$'s, removing the first coordinate decreases the size of each support by exactly one.
Thus
\(
|A_{n,i}|=2^{n-1}-1.
\)
Also, for $i\neq j$, removing the first coordinate does not affect the number of coordinates on which rows $i$ and $j$ disagree, because they agree there.
Hence
\(
|A_{n,i}\Delta A_{n,j}|=2^{n-1}.
\)

We now carry out the construction inside an atomless probability algebra.
Fix $n\ge 1$. By atomlessness, there exists a partition
\(
1=\bigsqcup_{j=1}^{2^n} b_j
\)
with $\mu(b_j)=2^{-n}$.

Interpreting each $A_{n,i}$ as a characteristic function on $[2^n]$, define
\(
a_{n,i}:=\bigsqcup_{j\in A_{n,i}} b_j.
\)

Then
\(
\mu(a_{n,i})=\frac{2^{n-1}-1}{2^n}=\frac12-\frac1{2^n},
\quad
\mu(a_{n,i}\Delta a_{n,j})=\frac{2^{n-1}}{2^n}=\frac12 \ (i\neq j).
\)

Thus every $a_{n,i}$ in this family witnesses
\[
\#^{ent}_{\ge 1/2}\{|\mu(x)-\mu(a_{n,i})|=0\}\ge 2^n-1.
\]
Hence we may take $c_n=a_{n,2}$ for every $n \geq 1$.
\hfill $\Box$

\medskip

Claim 1 shows that the entropy number corresponding
to each parameter $c_n$ constructed in Claim 2 is finite.
Therefore $APA$ does not eliminate $\exists^\infty$ in the entropy-based sense.

\section{Conclusion}

The equivalences established in this paper bring together
several aspects of stable continuous theories: finite
consistency, relative saturation, definability of canonical
bases, and the metric analogue of elimination of
$\exists^\infty$. For countable languages, these are
further connected to minimality in the continuous
Keisler order.

Of particular interest is the role of $E_\infty$.
While the formulation based on exact packing numbers
fails even in atomless probability algebras, the
definability of $E_\infty$, when considered in metric
imaginary sorts, provides precisely the characterization
of NFCP sought in analogy with the classical setting.
Thus the classical relationship between finite covers,
elimination of $\exists^\infty$, and beautiful pairs
admits a continuous counterpart.

\section*{Acknowledgements}
\normalfont
I am deeply grateful to Jinhe Ye and Kyle Gannon
for their guidance, generosity, and sustained support
throughout my doctoral research, which laid the
foundation for this paper. I would also like to thank James Hanson for his valuable insights on elimination of $\exists^\infty$.

\section*{AI disclosure}
\normalfont
The general framework of beautiful pairs and the
definition of $E_\infty$ originate in my doctoral
dissertation.

In developing the present paper, I used ChatGPT (OpenAI)
to assist with typesetting, exposition, and the
refinement of mathematical arguments. Its substantive
contributions include the development of proofs of
the implications (iii)$\Rightarrow$(i) and
(i)$\Leftrightarrow$(ii) in Theorem A, the forward
implication in Proposition~\ref{regul}, and the
implications (b)$\Rightarrow$(c) and
(c)$\Rightarrow$(a) in Theorem~\ref{packthm}. I have reviewed and revised these proofs and take
full responsibility for the mathematical content
of this paper.

\bibliographystyle{asl}
\bibliography{references}
\end{document}